\documentclass[english]{article}
\usepackage[T1]{fontenc}
\usepackage{amsmath}
\usepackage{amsthm}
\usepackage{amssymb}
\usepackage{stackrel}
\usepackage{multirow}
\usepackage{array}
\usepackage{tabularx}
\usepackage {graphicx} 
\graphicspath{ {./images/} }

\makeatletter
\numberwithin{equation}{section}
\theoremstyle{plain}
\newtheorem{thm}{Theorem}[section]
\newtheorem{lemma}[thm]{Lemma}
\newtheorem{prop}[thm]{Proposition}

\newtheorem*{cited-theorem-A}{Theorem A}
\newtheorem*{cited-theorem-B}{Theorem B}

\theoremstyle{definition}
\newtheorem{example}[thm]{Example}
\newtheorem{remark}[thm]{Remark}

\@ifundefined{date}{}{\date{}}
\makeatother

\theoremstyle{plain}

\usepackage[english]{babel}
\addto\captionsenglish{}
\addto\captionsenglish{}
\addto\captionsenglish{}
\renewcommand{\proofname}{\textbf{Proof}}

\def\Thanks#1{\gdef\thefootnote{\arabic{footnote}}\thanks{#1}}
\def\ThanksComma#1{\gdef\thefootnote{\arabic{footnote},}\thanks{#1}{}}

\newcommand{\disp}{\displaystyle}

\def\Thanks#1{\gdef\thefootnote{\arabic{footnote}}\thanks{#1}}
\def\ThanksComma#1{\gdef\thefootnote{\arabic{footnote},}\thanks{#1}{
}}
\newcommand\Item[1][]{%
  \ifx\relax#1\relax  \item \else \item[#1] \fi  \abovedisplayskip=0pt\abovedisplayshortskip=0pt~\vspace*{-\baselineskip}}

\usepackage{algorithm}
\usepackage[noend]{algpseudocode}
\floatstyle{ruled}
\newfloat{algorithm}{tbp}{loa}
\providecommand{\algorithmname}{Algorithm}
\floatname{algorithm}{\protect\algorithmname}

\makeatletter
\newcommand{\multiline}[1]{%
  \begin{tabularx}{\dimexpr\linewidth-\ALG@thistlm}[t]{@{}X@{}}
    #1
  \end{tabularx}
}
\makeatother

\makeatletter
\renewenvironment{proof}[1][\proofname]{\par
  \pushQED{\qed}%
  \normalfont\topsep6\p@\@plus6\p@\relax
  \trivlist
  \item[\hskip\labelsep\bfseries #1\@addpunct{.}]
}{%
  \popQED\endtrivlist\@endpefalse
}
\makeatother

\algdef{SE}[DOWHILE]{Do}{doWhile}{\algorithmicdo}[1]{\algorithmicwhile\ #1}%

\usepackage{comment} % for comments
\usepackage{siunitx} % units like km, kg, etc...
\usepackage{numprint}
\usepackage{wrapfig} % wrapped figure
\usepackage{xcolor} %  colors, tints, shades, tones, etc...
\usepackage{subcaption} % sub figures
\usepackage{hyperref} % clickable links in PDF
\usepackage{setspace} % spacing between lines
\usepackage{mwe} % minimal working example
\usepackage{booktabs} % table tools
\usepackage{multirow} % multi rows in cell of table
\usepackage{rotating}
\usepackage{lscape}

\begin{document}

\title{Random Sums in Finite Abelian Groups}

\author{D.~Berend\ThanksComma{Department of Mathematics and Institute for the Theory of Computing, Ben-Gurion University, Beer Sheva 84105, Israel. E-mail: berend@bgu.ac.il}
\Thanks{Research supported in part by The Milken Families Foundation Chair in Mathematics.}
\and S.~Mamana\Thanks{Department of Computer Science, Shamoon College of Engineering (SCE), Beer Sheva 8410802, Israel. E-mail: shakema1@ac.sce.ac.il. Corresponding author}
\and T.~J.~Robinson\Thanks{Institute for the Theory of Computing, Ben-Gurion
University, Beer Sheva 84105, Israel.
E-mail: tomjosrob@gmail.com}}

\maketitle

\begin{abstract} 
Let $G$ be a finite abelian group of order $n$, and let $(x_1,\dots,x_n)$ be a uniformly random ordering of its elements. Let $N$ denote the number of distinct partial sums 
\[ 
x_1,\quad x_1+x_2,\quad \dots,\quad x_1+\cdots+x_n. 
\] 
Lev proved that 
\[ 
\mathbb E(N)>e^{-1}n 
\] 
and conjectured that 
\[ 
\mathbb E(N)=(1-e^{-1}+o(1))n 
\] 
as $n\to\infty$. We obtain new bounds on $\mathbb E(N)$, proving that 
\[ 
\frac12 n+O(1)\le \mathbb E(N)\le \frac{1+\log 2}{2}\,n+O(\log n). 
\] 
The lower bound improves Lev's estimate, while the upper bound provides the first nontrivial asymptotic upper bound for $\mathbb E(N)$. 
\end{abstract}



\section{Introduction}\label{intro}

Let $G$ be a finite abelian group of order $n$, and let $\pi=(x_1,\dots,x_n)$ be a permutation of its elements. Associated with $\pi$ is the sequence of partial sums 
\[ 
x_1,\; x_1+x_2,\; \dots,\; x_1+\cdots+x_n, 
\] 
and the set 
\[ 
S(\pi)=\{x_1,\; x_1+x_2,\; \dots,\; x_1+\cdots+x_n\}. 
\] 
Questions concerning sums of distinct group elements play a central role in additive combinatorics, and partial sums of permutations provide a natural setting in which such questions arise. 
Lev~\cite{L} investigated both extremal and probabilistic aspects of the quantity $|S(\pi)|$. On the extremal side, he considered the question how large or how small $|S(\pi)|$ can be among all permutations of~$G$. On the probabilistic side, one chooses $\pi$ uniformly at random and studies the resulting random variable 
\[ 
N=|S(\pi)|. 
\] 
Lev proved the following lower bound.

\begin{cited-theorem-A}[Lev {\cite{L}}]\label{T1}
If $\pi$ is a uniformly random permutation of $G$, then the number
$N=|S(\pi)|$ of distinct partial sums satisfies
\[
E(N)>e^{-1}n.
\]
\end{cited-theorem-A}

Lev further conjectured that the true asymptotic behavior of $E(N)$ is
\begin{equation}\label{levconjecture}
E(N)=(1-e^{-1}+o(1))n,
\end{equation}
as $n\to\infty$. Lev motivated this conjecture by analogy with the classical occupancy problem; see Subsection~\ref{subsec:occupancy} for further discussion.

In this paper we continue the probabilistic study of $N$. We obtain a new asymptotic lower bound and a nontrivial asymptotic upper bound for $E(N)$, thereby improving upon the estimate in Theorem~A. Section~\ref{sec: the main result} presents the main result, discusses its relation to Lev's conjecture through an occupancy heuristic, and provides supporting simulation data. Section~\ref{auxiliary results} presents several auxiliary results and their proofs. Section~\ref{sec:proof of main result} is devoted to the proof of the main result.

\section{The Main Result}
\label{sec: the main result}

\subsection{Expected number of distinct sums}
\label{subsec:expected}

Our main result provides asymptotically linear lower and upper bounds for $\mathbb E(N)$.
\begin{thm}\label{C}
As $n\rightarrow \infty$,
\begin{align}\label{2.2}
\dfrac{1}{2} \cdot n+O(1) \le \mathbb E(N)\le \dfrac{1+\log 2}{2} \cdot n +O(\log n) .
\end{align}
\end{thm}

The theorem substantially sharpens Lev's bound $\mathbb E(N)>e^{-1}n$ by complementing it with a linear upper bound and improving the lower-bound constant.

\subsection{Comparison with the Occupancy Problem}
\label{subsec:occupancy}

Lev's conjecture (\ref{levconjecture}) was motivated by a comparison with the classical occupancy problem, in which $n$ balls are thrown independently and uniformly at random into $n$ urns. Roughly speaking, if the partial sums behaved like independent uniformly distributed elements of the group, then the process of revealing successive partial sums would resemble repeatedly sampling from a set of $n$ possible values. Under this heuristic, the number of distinct partial sums would be expected to behave similarly to the number of occupied urns after $n$ independent throws of balls into $n$ urns. As observed by Lev~\cite{L}, this analogy suggests that approximately $e^{-1}n$ group elements should not occur among the partial sums, leading to the prediction.

Let $X_n$ denote the number of non-empty urns. It is well known, and easy to verify, that
\begin{align}\label{n3}
\mathbb E(X_n)=
n\left(1-\left(1-\frac{1}{n}\right)^n\right)
=(1-1/e)n+1/2e +O(1/n).
\end{align}
Furthermore (see, e.g., \cite{ONeill}),
\begin{align}\label{n4}
V(X_n)=(e^{-1}-2e^{-2})n+O(1).
\end{align}
Englund \cite{Englund} proved that $X_n$ is asymptotically normal:
\begin{align}
\frac{X_n-\mathbb E(X_n)}
{\sqrt{V(X_n)}}
\xrightarrow[\ n\to\infty\ ]{\ \mathcal{D}\ }
N(0,1).
\label{n6}
\end{align}
(In fact, his result applies more generally to not necessarily equal numbers of urns and balls, and is effective.)

\subsection{Simulations}\label{subsec:simulations}
We performed computational experiments for the family of abelian groups of order
$n=2^{12}=4096$ that are sums of up to two cyclic groups:
\[
\mathbb{Z}_2^j \oplus \mathbb{Z}_{2^{12-j}},
\qquad j=0,1,\ldots,11.
\]
For each group, we sampled $10^7$ uniformly random permutations of its elements and recorded the number of distinct partial sums obtained from each permutation. The empirical means and variances are reported in Table~\ref{table1}. The code used for the computational experiments is publicly available on GitHub:
\url{https://github.com/mamanash/partial-sums-experiments}.

\begin{table}[ht]
\centering
\setlength{\tabcolsep}{6pt}
\begin{tabular}{@{}c@{\hspace{4pt}}c@{\hspace{3pt}}lcc@{}}
\toprule
\multicolumn{3}{c}{\textbf{Group}} &
\textbf{Empirical Mean} &
\textbf{Empirical Variance} \\
\midrule
& & $\mathbb{Z}_{2^{12}}$ & 2589.71 & 397.99 \\
$(\mathbb{Z}_2)^1$ & $\oplus$ & $\mathbb{Z}_{2^{11}}$ & 2589.33 & 397.96 \\
$(\mathbb{Z}_2)^2$ & $\oplus$ & $\mathbb{Z}_{2^{10}}$ & 2589.35 & 398.12 \\
$(\mathbb{Z}_2)^3$ & $\oplus$ & $\mathbb{Z}_{2^9}$ & 2589.34 & 397.98 \\
$(\mathbb{Z}_2)^4$ & $\oplus$ & $\mathbb{Z}_{2^8}$ & 2589.34 & 398.05 \\
$(\mathbb{Z}_2)^5$ & $\oplus$ & $\mathbb{Z}_{2^7}$ & 2589.34 & 397.76 \\
$(\mathbb{Z}_2)^6$ & $\oplus$ & $\mathbb{Z}_{2^6}$ & 2589.36 & 397.85 \\
$(\mathbb{Z}_2)^7$ & $\oplus$ & $\mathbb{Z}_{2^5}$ & 2589.37 & 397.72 \\
$(\mathbb{Z}_2)^8$ & $\oplus$ & $\mathbb{Z}_{2^4}$ & 2589.40 & 398.05 \\
$(\mathbb{Z}_2)^9$ & $\oplus$ & $\mathbb{Z}_{2^3}$ & 2589.44 & 397.72 \\
$(\mathbb{Z}_2)^{10}$ & $\oplus$ & $\mathbb{Z}_{2^2}$ & 2589.52 & 398.06 \\
$(\mathbb{Z}_2)^{11}$ & $\oplus$ & $\mathbb{Z}_2$ & 2589.70 & 397.63 \\
\bottomrule
\end{tabular}
\caption{Empirical mean and variance of the number of distinct partial sums for groups of order $2^{12}$, based on $10^7$ random permutations for each group.}
\label{table1}
\end{table}

For comparison, consider the classical occupancy model in which $n$ balls are independently and uniformly distributed among $n$ cells. By~\eqref{n3}, for $n=4096$ the expected number of occupied cells is approximately 
$$(1-e^{-1})n+1/2e = 2589.35.$$

At first glance, the empirical means in Table~\ref{table1} appear to be remarkably consistent, and most of them are also very close to the occupancy-model prediction. A closer examination, however, reveals an interesting pattern: the means corresponding to the two extreme groups, \(\mathbb{Z}_{2^{12}}\) and \((\mathbb{Z}_2)^{12}\), are both approximately \(2589.7\), whereas those corresponding to the intermediate groups are generally much closer to \(2589.35\).

Although the differences are small in absolute terms, they are highly significant statistically. Indeed, the standard deviation in a single trial is approximately \(20\), so that the standard error of the empirical mean, based on \(10^7\) trials, is approximately \(0.0063\). Thus, the differences between the means for the extreme groups and those for most of the intermediate groups are several dozen standard errors.

This suggests that the expected number of distinct partial sums may depend on the group structure in a nontrivial way, even when the groups have the same order. It would be interesting to determine whether this dependence persists asymptotically and, in particular, whether the differences between the expected values for groups of the same order are always bounded by \(O(1)\).

\section{Auxiliary Results}\label{auxiliary results}

For a permutation $(x_1,\dots,x_n)$ of $G$, let 
\[ 
S_k=x_1+\cdots+x_k, \qquad 1\le k\le n, 
\] 
denote the $k$th partial sum. Since $N$ is the number of distinct values among $S_1,\dots,S_n$, its behavior is determined by collisions of the form $S_i=S_j$ with $i<j$. Such a collision occurs if and only if 
\[ 
x_{i+1}+\cdots+x_j=0, 
\] 
that is, if a sum of $k=j-i$ distinct elements equals $0$. 

Thus, a key step in Lev's proof, and in our proof of Theorem~\ref{C}, is the use of bounds for probabilities of the form 
\[ 
P(x_1+\cdots+x_k=0), 
\]
where $x_1,\dots,x_k$ are distinct elements of $G$ chosen uniformly at random.

The bounds in Lev's proof are sufficient to obtain the constant $e^{-1}$ in Theorem~A. To improve the estimates on $E(N)$ we need sharper bounds. Although our application concerns the event that a sum of $k$ distinct elements equals $0$, there is nothing special about the element $0$, and it is natural to study the distribution of such sums over all elements $g\in G$. Proposition~\ref{thmain} shows that, apart from the exceptional cases $k=2$ and $k=n-2$, these distributions are either exactly uniform or asymptotically uniform, depending on the arithmetic relationship between $k$ and $n$.

Recent work of Pach~\cite{P} and independently
Wang~\cite{J} established equidistribution results for sums of
distinct elements in finite abelian groups. For $g\in G$, let $A_k(g)$ denote the number of ordered $k$-tuples of distinct elements of $G$ whose sum is $g$.

\begin{cited-theorem-B}[Pach \cite{P}]
\label{T2}
Let $G$ be an abelian group of order $n$ and let $k$ be a positive integer. If $\min(k,n-k)$ is sufficiently large, then 
\[ 
A_k(g) = \frac1n\frac{n!}{(n-k)!} + \Delta, 
\] 
where 
\[ 
|\Delta| \le \left(\frac34\right)^k \frac1n\frac{n!}{(n-k)!}. 
\] 
\end{cited-theorem-B}

Pach's theorem already yields the asymptotic uniformity required for our application. We nevertheless include a direct proof of the almost uniform distribution, employing a different approach. Our proof yields a substantially sharper error term and simplifies some of the estimates in the proof of Theorem~\ref{C}.

For $k\ge1$, let $B_k(G)$ denote the set of ordered $k$-tuples of distinct elements of $G$. Our main distributional result is the following theorem.

\begin{prop}
\label{thmain}
Let $(x_1,\dots,x_k)$ be chosen uniformly at random from $B_k(G)$.
\begin{enumerate}
\item[\textnormal{(1)}]
If $\gcd(n,k)=1$, then
\[
P(x_1+\cdots+x_k = g) = \frac{1}{n},
\qquad g\in G.
\]
Conversely, if $\gcd(n,k)>1$, then the distribution is not uniform.
\item[\textnormal{(2)}]
If $k=2$ or $k=n-2$, then
\[
P(x_1+\cdots + x_k = g) \le \frac{1}{n-1},
\qquad g\in G.
\]
\item[\textnormal{(3)}]
If $3\le k\le n-3$, $\gcd(n,k)\ge2$, and $\beta$ is the least prime dividing both $n$ and $k$, then 
\[ 
\left|P(x_1+\cdots+x_k=g) - \frac1n \right| 
\le \dfrac{\binom{n/\beta}{k/\beta}} {\binom{n}{k}}, 
\] 
uniformly over $g\in G$.
\end{enumerate}
\end{prop}

\begin{remark}
The converse in Proposition~\ref{thmain}(1) is not explained merely by
divisibility considerations. Indeed, if the distribution were uniform, then
\[
n \mid \binom{n}{k}.
\]
While this divisibility fails in many cases with $\gcd(n,k)>1$, it may still
hold. For example,
\[
10 \mid \binom{10}{4}=210.
\]
Nevertheless, Proposition~\ref{thmain}(1) shows that exact uniformity never occurs
when $\gcd(n,k)>1$.
\end{remark}

\begin{example}
The exceptional cases $k=2$ and $k=n-2$ in
Proposition~\ref{thmain}(2) are genuine.
Indeed, if $G=\mathbb Z_2^j$ and $k=2$, then
\[
P(x_1+x_2=0)=0,
\qquad
P(x_1+x_2=g)=\frac1{n-1}
\quad(g\neq0).
\]
Thus one value is excluded entirely, while all other values occur with equal
probability. In particular, the estimate in
Proposition~\ref{thmain}(2) cannot in general be replaced by a two-sided
bound of the form
\[
P(x_1+\cdots+x_k=g)
=
\frac1n + O(n^{-2}).
\]
\end{example}

\begin{remark} The error term in Proposition~\ref{thmain}(3) is always smaller than the error term in Pach's theorem. More importantly for our purposes, it decays at least quadratically in $n$. By Lemma~\ref{binomials} below, 
\[ 
\frac{\binom{n/\beta}{k/\beta}}{\binom{n}{k}} = O\!\left(n^{-k(1-1/\beta)}\right). 
\] 
For $3\le k\le n-3$, the smallest possible exponent occurs for $(k,\beta)=(3,3)$ or $(k,\beta)=(4,2)$, and equals $2$. Consequently, 
\[ 
\frac{\binom{n/\beta}{k/\beta}}{\binom{n}{k}} = O(n^{-2}), 
\]
uniformly for all $3\le k\le n-3$. This uniform estimate will be used in the proof of Theorem~\ref{C}. 
\end{remark}

The proof of Proposition~\ref{thmain} relies on several auxiliary results.

\begin{lemma}\label{lem:translation}
Let $(x_1,\dots,x_k)$ be chosen uniformly at random from $B_k(G)$.
Then:
\[
P(x_1+\cdots+x_k=g+ka)
=
P(x_1+\cdots+x_k=g), \qquad g,a\in G.
\]
\end{lemma}

\begin{proof}
Define $T_a : B_k(G)\to B_k(G)$ by:
\[
T_a(x_1,\dots,x_k)=(x_1+a,\dots,x_k+a), \qquad (x_1,\dots,x_k)\in B_k(G).
\]
Clearly, $T_a$ is a bijection of $B_k(G)$.
Moreover,
\[
(x_1+a)+\cdots+(x_k+a)
=
(x_1+\cdots+x_k)+ka.
\]
Thus $T_a$ sends the event $\{x_1+\cdots+x_k=g\}$ bijectively onto
$\{x_1+\cdots+x_k=g+ka\}$, and hence
the two events are equi-probable.
\end{proof}

\begin{lemma}\label{lem:automorphism}
Let $(x_1,\dots,x_k)$ be chosen uniformly from $B_k(G)$.
For any automorphism $\varphi\in\mathrm{Aut}(G)$,
\[
P(x_1+\cdots+x_k=\varphi(g))
=
P(x_1+\cdots+x_k=g), \qquad g\in G.
\]
\end{lemma}

\begin{proof}
Define $\Phi : B_k(G)\to B_k(G)$ by:
\[
\Phi(x_1,\dots,x_k)=(\varphi(x_1),\dots,\varphi(x_k)), \qquad (x_1,\dots,x_k)\in B_k(G).
\]
Since $\varphi$ is a bijective homomorphism preserving distinctness,
$\Phi$ is a bijection of $B_k(G)$.
Because
\[
\varphi(x_1)+\cdots+\varphi(x_k)
=
\varphi(x_1+\cdots+x_k),
\]
the map $\Phi$ sends the event $\{x_1+\cdots+x_k=g\}$ bijectively onto
$\{x_1+\cdots+x_k=\varphi(g)\}$.
Uniform measure is preserved, so the probabilities are equal.
\end{proof}

\begin{lemma}
\label{lem:support}
Let $f_k(g)=P(x_1+\cdots+x_k=g)$ denote the distribution of $k$-term
ordered sums.  If $\chi$ is a character of $G$ with $\chi^k\neq 1$, then
\[
\widehat{f_k}(\chi)=0.
\]
\end{lemma}

\begin{proof}
By Lemma~\ref{lem:translation}, we have $f_k(g)=f_k(g+ka)$ for all $a\in G$.
Taking Fourier transforms,
\[
\widehat{f_k}(\chi)
=
\chi(ka)\,\widehat{f_k}(\chi),
\qquad a\in G.
\]
If $\chi^k\neq 1$, then $\chi(ka)\neq 1$ for some $a$, which implies
$\widehat{f_k}(\chi)=0$.
\end{proof}

\begin{lemma}
\label{binomials}
Let $a,b$ be integers with $a>b\ge 1$. Then the function
\[
f(m) = \binom{am}{bm}, \qquad m\in\mathbb{N},
\]
is increasing in $m$.
\end{lemma} 

\begin{proof} By Vandermonde's identity, 
\[ 
\begin{array}{rcl} 
\disp\binom{a(m+1)}{b(m+1)} & = & \disp \sum_{j=0}^{b(m+1)} \binom{am}{j} \binom{a}{\,b(m+1)-j\,} \\\\
\disp & \ge & \disp \binom{am}{bm}\binom{a}{b}\\\\
\disp & > & \disp \binom{am}{bm}. 
\end{array}
\] 
Thus $f(m)$ is strictly increasing. 
\end{proof}

For $g\in G$, let $B_k(g)$ be the set of ordered $k$-tuples
$(h_1,\dots,h_k)$ of distinct elements of $G$ satisfying
$h_1+\cdots+h_k=g$.
For $g\in G$, we write
\[
A_k(g)=|B_k(g)|
\]
for the number of ordered $k$-tuples of distinct elements summing to $g$.  
The average value is
\[
\overline{A_k}
= \frac{1}{n}\sum_{g\in G} A_k(g)
= (n-1)(n-2)\cdots(n-k+1).
\] 
Further let
\[
U = \max_{g\in G} \bigl|A_k(g) - \overline{A_k}\bigr|.
\]

\begin{prop}\label{main}
\begin{enumerate}
\item[\textnormal{(1)}] If $\gcd(n,k)=1$, then $U=0$.
\item[\textnormal{(2)}] If $\gcd(n,k)>1$, then
\[
U \le k!\binom{n/\beta}{\,k/\beta\,}.
\]
\end{enumerate}
\end{prop}

\begin{proof}
List the elements of $G$ as $g_1,\dots,g_n$, and let
$\chi_1,\dots,\chi_n$ be all characters of $G$, with $\chi_1$ the trivial
character.  Let
\[
M = (\chi_i(g_j))_{1\le i,j\le n}
\]
be the character matrix of $G$, and write
\[
\mathbf{A}_k = (A_k(g_1),\dots,A_k(g_n))^T,
\qquad
\widetilde{\mathbf{A}}_k = \overline{A_k}\,\mathbf{J}_n,
\]
where $\mathbf{J}_n$ is the all-ones vector.

Fix a nontrivial character $\chi_j$, and let $m = |\chi_j(G)|$. Then $\chi_j(G)$ is the group $\mu_m$ of all $m$-th roots of unity. Since $\chi_j$ is a homomorphism, its kernel has size $n/m$, so each $\zeta\in\mu_m$ occurs exactly $n/m$ times among the values $\chi_j(g)$ as $g$ ranges over $G$. 

The $j$th coordinate of $M\mathbf{A}_k$ is
\[
(M\mathbf{A}_k)_j=\sum_{g\in G}A_k(g)\,\chi_j(g).
\]
For this fixed $j$, consider the exponential generating function
\[
F_j(x)=\sum_{k\ge0}\frac{(M\mathbf{A}_k)_j}{k!}\,x^k.
\]
Expanding the product
\[
\prod_{g\in G}\bigl(1-(-x)\chi_j(g)\bigr),
\]
a term of degree $k$ arises by choosing $k$ distinct elements
$g_{j_1},\dots,g_{j_k}$ of $G$ and taking the factor $-(-x)\chi_j(g_{j_r})$
from each corresponding bracket.  Each choice of $k$ distinct elements
contributes $k!$ ordered tuples, so the coefficient of $x^k$ is
\[
\frac{1}{k!}\sum_{g\in G}A_k(g)\,\chi_i(g)
=\frac{(M\mathbf{A}_k)_j}{k!}.
\]
Thus
\[
F_j(x)
=\prod_{g\in G}(1-(-x)\chi_j(g)).
\]
Since each $\zeta\in\mu_m$ occurs exactly $n/m$ times among the values
$\chi_j(g)$, we may rewrite this product as
\[
F_j(x)
=\prod_{\zeta^m=1}\bigl(1-(-x)\zeta\bigr)^{n/m}.
\]
Using the identity $\prod_{\zeta^m=1}(1-t\zeta)=1-t^m$ with $t=-x$, we obtain
\begin{equation}\label{product}
F_j(x)=\bigl(1-(-x)^m\bigr)^{n/m}.
\end{equation}
Expanding,
\begin{equation}\label{power}
\bigl(1-(-x)^m\bigr)^{n/m}
=
\sum_{l\ge0}\binom{n/m}{l}\bigl(-(-x)^m\bigr)^l
=
\sum_{l\ge0}\binom{n/m}{l}(-1)^{l(1+m)}x^{lm}.
\end{equation}
Reading off the coefficient of $x^k$ in $F_j(x)$ gives
\[
\frac{(M\mathbf{A}_k)_j}{k!}
=
\begin{cases}
\disp (-1)^{k+k/m}\binom{n/m}{\,k/m\,}, & \qquad m\mid k,\\
\disp 0, & \qquad m\nmid k.
\end{cases}
\]

Next we compute $M\widetilde{\mathbf{A}}_k$. Since 
$\widetilde{\mathbf{A}}_k=\overline{A_k}\,\mathbf{J}_n$, we have
\[
(M\widetilde{\mathbf{A}}_k)_j
= \overline{A_k}\sum_{g\in G}\chi_j(g).
\]
The orthogonality relations for characters imply
\[
\sum_{g\in G}\chi_i(g)
=
\begin{cases}
n, &\qquad i=1,\\\\
0, &\qquad i\ge 2.
\end{cases}
\]
Therefore
\[
M\widetilde{\mathbf{A}}_k
=
\begin{pmatrix}
\overline{A_k}\,n\\
0\\
\vdots\\
0
\end{pmatrix}
=
\begin{pmatrix}
k!\binom{n}{k}\\
0\\
\vdots\\
0
\end{pmatrix}.
\]

To compare ${\bf A}_k$ with its average $\widetilde{\mathbf{A}}_k$, we use the
orthogonality relation $M\overline{M}^{\,T}=nI$.  This gives
\begin{align*}
\|\widetilde{\mathbf{A}}_k-{\bf A}_k\|_2^2
&= \langle \widetilde{\mathbf{A}}_k-{\bf A}_k,\; \widetilde{\mathbf{A}}_k-{\bf A}_k \rangle \\
&= \frac{1}{n}\,\langle M(\widetilde{\mathbf{A}}_k-{\bf A}_k),\; M(\widetilde{\mathbf{A}}_k-{\bf A}_k) \rangle\\
&= \frac{1}{n}\sum_{i=1}^{n}
\left( (M\widetilde{\mathbf{A}}_k)_i - (M{\bf A}_k)_i \right)^2 .
\end{align*}

Since the first coordinates of $M\widetilde{\mathbf{A}}_k$ and $M{\bf A}_k$ are both
$k!\binom{n}{k}$, their difference is zero, and therefore
\begin{align*}
\|\widetilde{\mathbf{A}}_k-{\bf A}_k\|_2^2
&= \frac{1}{n}\sum_{\substack{i=2 \\ |\chi_i(G)| \mid k}}^{n}
\left(
k!\,(-1)^{\,k+k/|\chi_i(G)|}\,
\binom{n/|\chi_i(G)|}{\,k/|\chi_i(G)|}
\right)^2 \\\\
&= \frac{1}{n}\sum_{\substack{i=2 \\ |\chi_i(G)| \mid k}}^{n}
\left(
k!\,\binom{n/|\chi_i(G)|}{\,k/|\chi_i(G)|}
\right)^2 .
\end{align*}
Since
\[
U=\max_{g\in G}|\overline{A_k}-A_k(g)|
=\|\widetilde{\mathbf{A}}_k-{\bf A}_k\|_\infty
\le \|\widetilde{\mathbf{A}}_k-{\bf A}_k\|_2,
\]
we obtain
\begin{align*}
U
&\le 
\sqrt{\frac{1}{n}\sum_{\substack{i=2 \\ |\chi_i(G)| \mid k}}^{n}
\left(
k!\binom{n/|\chi_i(G)|}{\,k/|\chi_i(G)|}
\right)^2 }.
\end{align*}

For any nontrivial character $\chi_i$ with $|\chi_i(G)|\mid k$ we have
$|\chi_i(G)|\ge \beta$, and both $|\chi_i(G)|$ and $\beta$ divide $n$ and $k$.
By Lemma~\ref{binomials},
\[
\binom{n/|\chi_i(G)|}{\,k/|\chi_i(G)|}
\le
\binom{n/\beta}{\,k/\beta}.
\]
To bound the number of nonzero terms, we use the trivial estimate that there are at most $n-1$ nontrivial characters. Therefore 
\[ 
\|\widetilde{\mathbf{A}}_k-{\bf A}_k\|_2^2 \le \frac{1}{n}\,(n-1) \left( k!\binom{n/\beta}{\,k/\beta} \right)^2 < \left( k!\binom{n/\beta}{\,k/\beta} \right)^2. 
\] 
Hence 
\[ U = \|\widetilde{\mathbf{A}}_k-{\bf A}_k\|_\infty \le \|\widetilde{\mathbf{A}}_k-{\bf A}_k\|_2 \le k!\binom{n/\beta}{\,k/\beta}. 
\]
This proves the desired bound.

\end{proof}

\begin{proof}[Proof of Proposition~\ref{thmain}]
We treat the three cases separately.

\begin{enumerate}
\item[\textnormal{(1)}]
For $t\in G$, translate a $k$-tuple by $t$:
\[
(x_1,\dots,x_k) \mapsto (x_1+t,\dots,x_k+t).
\]
This preserves distinctness, so every orbit in $B_k(G)$ has size $n$.
If $(x_1,\dots,x_k)$ has sum $S$, then the translated tuple has sum
\[
(x_1+t)+\cdots+(x_k+t) = S + k t.
\]
Because $\gcd(n,k)=1$, the map $t\mapsto k t$ is a bijection of $G$.
Thus, as $t$ runs over $G$, the values $S+k t$ run over all of $G$
exactly once.  Hence each orbit contributes exactly one $k$-tuple to
each $g\in G$.  Therefore
\[
P(x_1+\cdots+x_k = g) = \frac{1}{n}.
\]
To prove the converse, let $\beta$ be a prime divisor of both $n$ and $k$. Since $\beta$ divides $n$, the group $G$ contains an element of order $\beta$. By duality, $G$ therefore admits a character $\chi=\chi_j$ of order $\beta$. By \eqref{power}, 
\[ 
(M\mathbf A_k)_j = \pm k!\binom{n/\beta}{k/\beta} \neq 0. 
\] 
If the distribution were uniform, then all nontrivial Fourier coefficients would vanish. Hence the distribution cannot be uniform.

\item[\textnormal{(2)}]
We first treat $k=2$.  For each choice of $x_1$, the equation
$x_1+x_2=g$ has at most one solution in $x_2$, and this solution is
forbidden only when $2x_1=g$.  Thus there are at most $n$ valid ordered
pairs, giving
\[
P(x_1+x_2=g)\le \frac{n}{n(n-1)}=\frac{1}{n-1}.
\]
For $k=n-2$ we use complement symmetry. A tuple $(x_1,\dots,x_{n-2})$ has sum $g$ if and only if the two omitted elements $y_1,y_2$ satisfy 
\[ 
y_1+y_2=T-g, 
\] 
where $T=\sum_{h\in G} h$. Since every element of $G$ appears exactly once either in the tuple or in its complement, the sum of a tuple and the sum of its complement is always equal to $T$. This correspondence yields 
\[ 
A_{n-2}(g)=A_2(T-g), 
\] 
and therefore 
\[ 
P_{n-2}(g)=P_2(T-g)\le \frac{1}{n-1}. 
\]

\item[\textnormal{(3)}]
We have
\[
\begin{array}{rcl}
P(x_1+\cdots+x_k=g) 
& = & \dfrac{A_k(g)}{|B_k(G)|} \\\\
& = & \dfrac{\overline{A_k}+ (A_k(g)-\overline{A_k})}{{k!}\binom{n}{k}} \\\\
& = & \dfrac{1}{n} + \dfrac{A_k(g)-\overline{A_k}}{{k!}\binom{n}{k}},
\end{array}
\]
Since by Proposition~\ref{main}, 
\[ 
|A_k(g)-\overline{A_k}| \le k!\binom{n/\beta}{k/\beta}, 
\] 
we get
\[ 
\left|P(x_1+\cdots+x_k=g) - \frac1n \right| \le  \dfrac{\binom{n/\beta}{k/\beta}} {\binom{n}{k}}. 
\]
The case $n/2<k\le n-3$ follows by the same complement argument as in part~\textnormal{(2)}. Indeed, 
\[ 
A_k(g)=A_{n-k}(T-g), 
\] where $T=\sum_{h\in G}h$, and $\overline{A_k}=\overline{A_{n-k}}$. Applying the estimate already established for $n-k$ completes the proof.
\end{enumerate}
\end{proof}

\section{Proof of Theorem~\ref{C}}
\label{sec:proof of main result}

\begin{enumerate}
\item We start with the lower bound in~\eqref{2.2}.
For $i>1$, let $S_i = x_1 + \cdots + x_i$ and let
\[
C_i = \{\exists\,\ell<i : S_i = S_\ell\},
\]
denote the event that the $i$th partial sum coincides with an earlier one.  
For $1 \le \ell \le i-3$, the sum $x_{\ell+1} + \cdots + x_i$ has length $k = i-\ell \ge 3$.
If moreover $k \le n-3$, we may apply Proposition~\ref{thmain}.

Since $k\ge3$, Proposition~\ref{thmain}(3) applies. If $\gcd(n,k)=1$, then the error term is $0$. Otherwise, 
\[ 
\left| P(x_{\ell+1}+\cdots+x_i=0)-\frac1n \right| \le \frac{\binom{n/\beta}{k/\beta}} {\binom{n}{k}}, 
\] 
where $\beta$ is the least prime dividing both $n$ and $k$. Since $\beta\ge2$, 
\[ 
\frac{\binom{n/\beta}{k/\beta}} {\binom{n}{k}} = O\!\left(n^{-k(1-1/\beta)}\right). 
\] 
For $3\le k\le n-3$, the smallest possible exponent occurs for $(k,\beta)=(3,3)$ or $(4,2)$, and equals $2$. Hence 
\[ 
P(x_{\ell+1}+\cdots+x_i=0) = \frac1n+O(n^{-2}), 
\] 
uniformly for all $3\le k\le n-3$.

There remains the exceptional case $k=n-2$, which can occur only when
$i=n$ and $\ell=2$. In that case
\[
x_3+\cdots+x_n=0
\]
is equivalent to
\[
x_1+x_2=0.
\]
By Proposition~\ref{thmain}(2),
\[
P(x_3+\cdots+x_n=0)
=
P(x_1+x_2=0)
\le \frac{1}{n-1}.
\]
This occurs for only one pair $(i,\ell)$. Consequently, omitting it
changes the estimate for $E(N)$ by at most $1/(n-1)=O(1/n)$, which is
absorbed into the final $O(1)$ term.

For $\ell = i-2$, the sum has length $2$, and Proposition~\ref{thmain}(2)
gives
\[
P(x_{i-1}+x_i=0)\le \frac{1}{n-1}.
\]

For $\ell=i-1$, the event $S_i=S_{i-1}$ is equivalent to $x_i=0$.
Since each position of the random permutation is equally likely to contain
the unique zero element,
\[
P(S_i=S_{i-1})
=
\frac{1}{n}.
\]

Combining these bounds, we obtain
\[
P(C_i)
\le
(i-3)\left(\frac{1}{n}+O\!\left(\frac{1}{n^2}\right)\right)
+\frac{1}{n-1}
+\frac{1}{n}
=
\frac{i-1}{n}
+
O\!\left(\frac{i}{n^2}\right),
\]
and therefore
\[
P(\overline{C_i})
=
1-P(C_i)
\ge
1-\frac{i-1}{n}
+
O\!\left(\frac{i}{n^2}\right).
\]
The expected number of distinct partial sums is
\[
E(N)
= \sum_{i=1}^n P(\overline{C_i}).
\]
Since $P(\overline{C_1})=1$, we obtain
\begin{align*}
E(N)
&\ge 1 + \sum_{i=2}^n \left(1 - \frac{i-1}{n}\right)
   + O\!\left(\sum_{i=2}^n \frac{i}{n^2}\right) \\
&= 1 + \sum_{m=1}^{n-1} \left(1 - \frac{m}{n}\right)
   + O(1) \\
&= 1 + \left((n-1) - \frac{1}{n}\cdot\frac{(n-1)n}{2}\right)
   + O(1) \\
&= \frac{n+1}{2} + O(1) \\
&= \frac{n}{2} + O(1).
\end{align*}

\item To obtain the upper bound, we estimate the expected number of repeated partial sums. Let \( \mathcal{D} \) be the set of indices \( j \in \{2, \dots, n\} \) such that \( S_j \) coincides with some earlier partial sum \( S_i \) for \( i < j \) and put $D=|\mathcal{D}|$.

Let us estimate \( E(D) \): 
\[
E(D) = \sum_{1 \le i < j \le n} P(S_j = S_i\neq S_1,\ldots, S_{i-1}).
\]
Write:
\[
P(S_j =S_i\neq S_1,\ldots ,S_{i-1}) = P(S_j=S_i) \cdot P(S_i\neq S_1,\ldots ,S_{i-1} \mid S_j= S_i).
\]
As in the preceding part, for $3\leq j-i\leq n-3$:
\[
P(S_j = S_i) = \frac{1}{n} + O\left( \frac{1}{n^2} \right).
\]

Now, if the elements \( x_l \) are fixed for all \( l \in \{1, \dots, i-1\} \cup \{i+1, \dots, j\} \), when choosing \( x_i \), there are still \( n - j + 1 \) available options. Among these, at most \( i - 1 \) choices yield a partial sum \( S_i = x_1 + \cdots + x_i \) that coincides with one of the earlier sums \( S_1, \dots, S_{i-1} \). Therefore, the probability that \( S_i \) is not equal to some earlier partial sum, given \( S_j = S_i \), satisfies
\[
P(S_i \neq S_1, \dots, S_{i-1} \mid S_j = S_i) \geq \frac{n - j - i + 2}{n - j + 1}.
\]
Hence
\begin{align*}
E(D)
&= \sum_{1 \le i < j \le n} P(S_j=S_i) \cdot P(S_i\neq S_1,\ldots S_{i-1} \mid S_j= S_i) \\
&\ge \sum_{i=1}^{n/2-2} \sum_{j=i+3}^{n-i-1} \left(\frac{1}{n}+ O \left(\frac{1}{n^2}\right)\right) \cdot \frac{n-j-i+2}{n-j+1} \\
&\ge\sum_{i=1}^{n/2-2} \sum_{j=i+3}^{n-i-1} \left[ \frac{1}{n} \cdot \frac{n-j-i+2}{n-j+1} + O\left(\frac{1}{n^2}\right) \cdot \frac{n-j-i+2}{n-j+1} \right] \\
&= \frac{1}{n} \sum_{i=1}^{n/2-2} \sum_{j=i+3}^{n-i-1}  \frac{n-j-i+2}{n-j+1} + O(1).
\end{align*}
Now we estimate the inner sum on the right-hand side:
\begin{align*}
\sum_{j = i+3}^{n-i-1} \frac{n - j - i + 2}{n - j + 1}
&= \sum_{j = i+3}^{n-i-1} \left(1-\frac{i-1}{n-j+ 1}\right) \\
&=(n - 2i - 3)-(i - 1) \sum_{j=i+3}^{n -i-1} \frac{1}{n - j+1}\\
&=(n - 2i - 3)-(i - 1)\sum_{\ell = i + 2}^{n - i - 2} \frac{1}{\ell}\\
&=(n - 2i - 3)-(i - 1)( H_{n - i - 2} - H_{i+1}),
\end{align*}
where $H_k=1+1/2+1/3+\cdots +1/k$ are the harmonic numbers.
Using the standard asymptotic approximation
\[ H_m = \log m + \gamma + \frac{1}{2m} - \frac{1}{12m^2} + \cdots, \]
we obtain:
\[
H_{n - i - 2} - H_{i+1} = \log \frac{n - i - 2}{i+1} + O\left( \frac{1}{i+1} + \frac{1}{n - i} \right).
\]
Therefore, for $i\leq n/2-2$
\begin{equation*}\label{sum1}
\sum_{j = i+3}^{n-i-1} \frac{n - j - i + 2}{n - j + 1}
= (n - 2i - 3) - (i - 1)\log\frac{n - i - 2}{i+1} + O(1).
\end{equation*}

Substituting in the double sum, we obtain:
\begin{equation}\label{dsum}
\begin{array}{rcl}
\disp\sum_{i = 1}^{n/2 - 2} \disp\sum_{j = i+3}^{n-i-1} \frac{n - j - i + 2}{n - j + 1}
&=& \disp\sum_{i = 1}^{n/2 - 2} (n - 2i - 3)
  - \disp\sum_{i = 1}^{n/2 - 2} (i - 1)\log\frac{n - i - 2}{i+1} \\
& & + \disp\sum_{i = 1}^{n/2 - 2} O(1).
\end{array}
\end{equation}
First, for the linear term:
\begin{equation}\label{fir}
\begin{array}{rcl}
\disp\sum_{i=1}^{n/2 - 2} (n - 2i - 3)
&=&(n-3)\cdot\lfloor n/2-2\rfloor - \lfloor n/2-2\rfloor \cdot\lfloor n/2-1\rfloor\\
& \ge& (n-3)^2/2 - n^2/4\\
&=&\disp\frac{n^2-12n+18}{4}.
\end{array}
\end{equation}
As to the second term, 
\begin{equation}\label{sec}
\begin{array}{rcl}
\disp\sum_{i=1}^{n/2 - 2} (i - 1)\log\frac{n - i - 2}{i+1}
&=&\disp\sum_{i=1}^{n/2 - 2} (i - 1)\log(n - i - 2) \\
& & \disp - \sum_{i=1}^{n/2 - 2} (i - 1)\log(i+1).
\end{array}
\end{equation}
We have to estimate the two sums on the right-hand side:
\[
T_1=\sum_{i=1}^{n/2-2} (i-1)\log(n-i-2),
\qquad
T_2=\sum_{i=1}^{n/2-2} (i-1)\log(i+1).
\]
The functions $f_1$ and $f_2$, given by
\[
f_1(x)=(x-1)\log(n-x-2),\qquad f_2(x)=(x-1)\log(x+1)
\]
are easily seen to be increasing for $x\in[1,n/2]$ (for all sufficiently large~$n$). Hence, with $m=n/2-2$,
\[
\int_{0}^{m-1} f_k(x)\,dx \;\le\; \sum_{i=1}^{m} f_k(i) \;\le\; \int_{1}^{ m+1} f_k(x)\,dx,
\qquad k=1,2.
\]
In particular,
\begin{align}\label{T_k}
T_k = \int_{1}^{n/2} f_k(x)\,dx + O(n\log n), \qquad k=1,2.
\end{align}

Denote the integrals on the right-hand side of \eqref{T_k} by $I_1$ and $I_2$. It is easy to see that, replacing these integrals by the simpler looking integrals
\[
I'_1=\int_{1}^{n/2} x\log(n-x)\,dx,
\]
and
\[
I'_2=\int_{1}^{n/2} x\log x\,dx,
\]
we introduce a further error of at most $O(n\log n)$. A routine calculation yields
\begin{align*}
I'_1 &=\frac{n^2-1}{2}\log(n-1) - \frac{3n^2}{8}\log\frac{n}{2} - \frac{5n^2}{16} + \frac{n}{2} + \frac{1}{4}\\
&= \dfrac{n^2}{8}\log n + \left(\frac{3\log 2}{8} - \frac{5}{16}\right) n^2 +O(n).
\end{align*}
and
\begin{align*}
I'_2&=\frac{n^{2}}{8}\log\frac{n}{2}
-\frac{n^{2}-4}{16}\\
&= \dfrac{n^2}{8}\log n -\left( \frac{\log 2}{8} + \frac{1}{16}\right) n^2 +O(n).
\end{align*}
Returning to \eqref{sec}, we obtain
\begin{align*}
\sum_{i=1}^{n/2 - 2} (i - 1)\log\frac{n - i - 2}{i+1}=\left(\frac{\log 2}{2}-\frac{1}{4}\right)n^2+O(n).
\end{align*}

By \eqref{fir} and \eqref{sec}
\begin{align*}
\sum_{i = 1}^{n/2 - 1} \sum_{j = i+3}^{n-i} \frac{n - j - i + 2}{n - j + 1}
&\geq\frac{n^2-12n+18}{4}
- \left(\frac{\log 2}{2}-\frac{1}{4}\right)n^2+O(n\log n) \\
&= \frac{1-\log 2}{2}\:n^2+O(n\log n).
\end{align*}

Therefore
\begin{align*}
E\big(D\big)
&\ge \frac{1}{n}\left(\frac{1-\log 2}{2}\:n^2+O(n\log n)\right)\\
&=\frac{1-\log 2}{2}\:n+O(\log n).
\end{align*}

Now $N = n-D$, so that
\begin{align*}
E\big(N\big)&=
n-E\big(D\big)\\
&\leq n-\left(\frac{1-\log 2}{2}\:n+O(\log n)\right)\\
&=\frac{1+\log 2}{2}\:n+O(\log n).
\end{align*}
\end{enumerate}
This completes the proof.

\bibliographystyle{abbrvurl}
\bibliography{refs}

@article{BM,
  author    = {Berend, Daniel and Mamana, S.},
  title     = {On Random Permutations of Finite Groups},
  journal   = {Journal of Algebraic Combinatorics},
  volume    = {54},
  number    = {2},
  pages     = {515--528},
  year      = {2021}
}

@article{L,
  author  = {Lev, Vsevolod F.},
  title   = {Permutations in {Abelian} Groups and the Sequence $n! \pmod p$},
  journal = {European Journal of Combinatorics},
  volume  = {27},
  number  = {5},
  pages   = {635--643},
  year    = {2006},
  doi     = {10.1016/j.ejc.2005.03.003}
}

@unpublished{P,
  author    = {Pach, P{\'e}ter P{\'a}l},
  title     = {Equidistribution of subset sums},
  note      = {arXiv preprint arXiv:2505.12496},
  year      = {2025},
  doi   =   {10.48550/arXiv.2505.12496}
}

@article{J,
  author    = {Wang, J.},
  title     = {The asymptotic uniform distribution of subset sums},
  journal   = {European Journal of Combinatorics},
  volume    = {131},
  pages     = {104239},
  year      = {2026},
  doi     = {10.1016/j.ejc.2025.104239}
}

@article{Englund,
author    = {Englund, Gunnar},
title     = {A Remainder Term Estimate for the Normal Approximation in Classical Occupancy},
journal   = {The Annals of Probability},
volume    = {9},
number    = {4},
pages     = {684--692},
year      = {1981},
doi       = {10.1214/aop/1176994376}
}

@article{ONeill,
author    = {O'Neill, Ben},
title     = {The Classical Occupancy Distribution: Computation and Approximation},
journal   = {The American Statistician},
volume    = {75},
number    = {4},
pages     = {364--375},
year      = {2021},
doi       = {10.1080/00031305.2019.1699445}
}

\end{document}